\documentclass[a4paper]{amsart}
\usepackage[latin1]{inputenc}
\usepackage{amssymb}
\usepackage{amsmath}
\usepackage{mathrsfs}
\usepackage{mathtools}
\usepackage{amsthm}
\usepackage{amsfonts}
\usepackage{textcomp}
\usepackage{graphicx}
\usepackage[pdftex]{color}
\usepackage{paralist}
\usepackage[shortlabels]{enumitem}
\usepackage{hyperref}
\hypersetup{hidelinks}
\usepackage{comment}
\usepackage{tikz}
\usepackage{tikz-cd}
\usetikzlibrary{arrows.meta}
\usepackage[arrow, matrix, curve]{xy}
\usepackage[colorinlistoftodos]{todonotes}
\usepackage{xcolor}
\usepackage{tikz-cd}

\newtheorem*{corollary*}{Corollary}
\newtheorem{theorem}{Theorem}[section]
\newtheorem*{theorem*}{Theorem}

\newtheorem{corollary}[theorem]{Corollary}
\newtheorem{Question M}[theorem]{Question M}
\newtheorem{Conjecture S}[theorem]{Conjecture S}
\newtheorem{Conjecture K}[theorem]{Conjecture K}
\newtheorem{lemma}[theorem]{Lemma}
\newtheorem{proposition}[theorem]{Proposition}

\newtheorem*{claim*}{Claim}

\theoremstyle{definition}
\newtheorem{definition}[theorem]{Definition}

\newtheorem*{theorem }{Theorem}
\newtheorem{remark}[theorem]{Remark}
\newtheorem{example}[theorem]{Example}

\theoremstyle{remark}

\numberwithin{equation}{theorem}

\makeatletter
\renewcommand*\env@matrix[1][\arraystretch]{%
  \edef\arraystretch{#1}%
  \hskip -\arraycolsep
  \let\@ifnextchar\new@ifnextchar
  \array{*\c@MaxMatrixCols c}}
\makeatother

\tikzset{myloop/.style={in=-30, out=30, looseness=7}}

\renewcommand{\mod}{\operatorname{mod}}

\newcommand{\Ext}{\operatorname{Ext}}
\newcommand{\rk}{\operatorname{rk}}

\newcommand{\im}{\operatorname{Im}}
\newcommand{\End}{\operatorname{End}}
\newcommand{\id}{\operatorname{id}}
\newcommand{\Hom}{\operatorname{Hom}}

\renewcommand{\top}{\operatorname{\mathrm{top}}}
\newcommand{\rad}{\operatorname{\mathrm{rad}}}
\newcommand{\Rad}{\operatorname{\mathrm{Rad}}}
\newcommand{\soc}{\operatorname{\mathrm{soc}}}

\newcommand{\Mag}{\operatorname{Mag}}

\DeclareMathOperator{\topm}{top}

\renewcommand{\mod}{\operatorname{mod}}

\newcommand{\Z}{\mathbb{Z}}

\renewcommand{\ker}{\mathrm{Ker}}

\newcommand{\Coker}{\operatorname{coker}}

\newcommand{\pdim}{\operatorname{pdim}}
\newcommand{\gldim}{\operatorname{gldim}}

\newcommand{\module}[2]{\mathcal{M}(#1,#2)}
\title{Selforthogonal algebras}
\date{\today}

\author[F.~Bauwens]{Finn Bauwens}
\address[F.~Bauwens]{Mathematical Institute of the University of Bonn, Endenicher Allee 60, 53115 Bonn, Germany}
\email{\detokenize{s6fibauw@uni-bonn.de}}
\author[C.~Hartung]{Carolin Hartung}
\address[C.~Hartung]{Mathematical Institute of the University of Bonn, Endenicher Allee 60, 53115 Bonn, Germany}
\email{\detokenize{hartung@math.uni-bonn.de}}
\author[R.~Marczinzik]{Ren\'e Marczinzik}%
\address[R.~Marczinzik]{Mathematical Institute of the University of Bonn, Endenicher Allee 60, 53115 Bonn, Germany}
\email{marczire@math.uni-bonn.de}
\author[E.~Poelders]{Emily Poelders}%
\address[E.~Poelders]{Mathematical Institute of the University of Bonn, Endenicher Allee 60, 53115 Bonn, Germany}
\email{emily.poelders@uni-bonn.de}
\author[S.~Schmitz]{Sven Schmitz}
\address[S.~Schmitz]{Mathematical Institute of the University of Bonn, Endenicher Allee 60, 53115 Bonn, Germany}
\email{\detokenize{sven.u.schmitz@uni-bonn.de}}

\subjclass[2020]{Primary 16G10; Secondary 16E10, 16E30, 16G60}
\keywords{Selforthogonal module, representation-finite algebra, locally representation-directed algebra, Nakayama algebra}

\begin{document}

\begin{abstract}
A module $M$ over a finite-dimensional algebra $A$ is selforthogonal if $\operatorname{Ext}_A^i(M,M)=0$ for all $i>0$. The algebra $A$ is called selforthogonal if every indecomposable $A$-module is selforthogonal. We show that selforthogonal algebras are representation-finite and of finite global dimension. Furthermore, we show that they are locally representation-directed and Schurian. We give a complete classification of selforthogonal Nakayama algebras in terms of their global dimension and magnitude. 
\end{abstract}
\maketitle

\section{Introduction}
Let $A$ always be a finite-dimensional $K$-algebra with $K$ an algebraically closed field and modules are finitely generated right $A$-modules unless otherwise stated.
An $A$-module $M$ is called \emph{selforthogonal} if $\Ext_A^i(M,M)=0$ for all $i>0$. The study of selforthogonal modules is a classical topic in representation theory; we refer for example to \cite[Chapter VI]{ASS} for tilting theory and to \cite{Ha} for a survey on selforthogonal modules. Selforthogonal modules also play an important role in several of the homological conjectures, such as the Tachikawa conjectures and the Auslander-Reiten conjecture, we refer for example to the survey \cite{Yam} and to \cite{Che,EM} for recent progress. 
We call the algebra $A$ \emph{selforthogonal} if every indecomposable $A$-module is selforthogonal. 
For example, every representation-directed algebra is selforthogonal, which is a classical result in representation theory, see \cite[Chapter IX]{ASS}.
Yet the class of selforthogonal algebras is much bigger, as we will see it can also contain algebras with non-acyclic quiver.
Nevertheless, our first main result will show that being selforthogonal is quite restrictive:
\begin{theorem} \label{maintheorem1intro}
A selforthogonal algebra is representation-finite and has finite global dimension.
\end{theorem}

Our second main theorem shows that selforthogonal algebras are locally representation-directed in the sense of Dr\"axler \cite{Dr}, meaning that every indecomposable module is a brick:
\begin{theorem}
Selforthogonal algebras $A$ are locally representation-directed. 
Furthermore, for any indecomposable projective $A$-modules $P,Q:$ $\dim \Hom_A(P,Q) \leq 1$, meaning that if $A$ is basic, then $A$ is Schurian.
\end{theorem}

Thus we have the inclusions of algebras
$$\{\text{representation-directed algebras}\} \subset \{\text{selforthogonal algebras}\} \subset \{\text{locally representation-directed algebras}\},$$
and we will see that all inclusions are actually strict.
For modern characterizations of locally representation-directed algebras using $\tau$-rigidity and lattices of pretorsion classes, we refer to \cite{MP1} and \cite{CFY}, respectively. For related developments on bricks and brick-directed algebras, see \cite{AIMP,MP3}, and for a survey on bricks, see \cite{MP2}.

Our third main result is a complete classification of selforthogonal Nakayama algebras in terms of their global dimension and magnitude. For this recall that the Cartan matrix of an algebra $A$ with $n$ simple modules is defined as 
\begin{equation*}
    C_A=([P(i):S(j)])_{i,j}
\end{equation*}
the multiplicity of $S(j)$ in $P(i)$,
where $S(j)$ denote the simple modules and $P_i$ the indecomposable projective modules.
The magnitude (see \cite{CKL}) is then defined to be 
\begin{equation*}
    \Mag(A)=\boldsymbol{1}^TC_A^{-1}\boldsymbol{1}\,,
\end{equation*}
that is the sum of all entries of the inverse of the Cartan matrix,
if $\gldim(A)<\infty$. Our third main theorem is then given as follows, where we note that we can assume finite global dimension as any selforthogonal algebra has finite global dimension by Theorem \ref{maintheorem1intro}:

\begin{theorem}
    Let $A$ be a connected Nakayama algebra of finite global dimension. Then $A$ is selforthogonal if and only if 
    \begin{equation*}
        \gldim(A)<2\Mag(A).
    \end{equation*}
\end{theorem}
As a corollary of this theorem, we will see that selforthogonal Nakayama algebras with $n$ simple modules have global dimension at most $n-1$. 

\section{Preliminaries}

\subsection{Finite-dimensional algebras}
%Since we work over an algebraically closed field, we can assume that algebras are given by quivers and admissible relations. For this, we use that 
Any finite-dimensional $K$-algebra is Morita equivalent to a basic one, and since $K$ is algebraically closed, any basic finite-dimensional algebra is a quiver algebra by \cite[Chapter II]{ASS}.
Since all module-theoretic properties studied in this paper (selforthogonality, representation-finiteness, finite global dimension, and the brick property) are invariant under Morita equivalence, we assume throughout that $A$ is basic and given by a quiver and admissible relations.
We denote quivers by $Q=(Q_0,Q_1,s,t)$, where $Q_0$ is the set of vertices, $Q_1$ the set of arrows, $s:Q_1 \rightarrow Q_0$ denotes the starting vertex and $t:Q_1 \rightarrow Q_0$ denotes the terminal vertex. In this paper we multiply arrows in a path algebra from left to right, that is, for
arrows $a:i\to j$ and $b:j\to k$ the product $ab$ denotes the path
$$
i\xrightarrow{a}j\xrightarrow{b}k.
$$
Let $\rad A$ be the Jacobson radical of $A$. For a module $M$ we write $\rad M = M\rad A$, $\top M=M/\rad M$ and $\soc M$ for its radical, top and socle, respectively. Since $K$ is algebraically closed, every simple $A$-module $S$ satisfies $\End_A(S)\cong K$. Let $e_1,\dots,e_n$ be the complete set of pairwise orthogonal primitive idempotents of $A$ corresponding to the vertices of the quiver and put $P(i)=e_iA$ and $S(i)=\top P(i)$. Then $P(1),\dots, P(n)$ is a complete set of pairwise non-isomorphic indecomposable projective $A$-modules and $S(1),\dots, S(n)$ is a complete set of pairwise non-isomorphic simple $A$-modules, where $P(i)$ is the projective cover of $S(i)$. Dually, $I(i)=D(Ae_i)$ runs through the indecomposable injective $A$-modules, where $D=\Hom_K(-,K)$ denotes the standard duality of $\mod A$ and $S(i) =\soc I(i)$.

The projective dimension of a module $M$ with minimal projective resolution
\[
\cdots\to P_2(M)\xrightarrow{d_2}P_1(M)\xrightarrow{d_1}P_0(M)\xrightarrow{d_0}M\to0
\]
is the maximal $l$ such that $P_l(M)\neq 0$ and denoted by $\pdim M$. A projective resolution is minimal if $\im d_j\subseteq \rad P_{j-1}$ for all $j\geq 1$ or equivalently $P_i(M)$ is the projective cover of $\Omega^iM$ for all $i\geq0$, where 
\[
\Omega^i M=\im d_i=\ker d_{i-1}\, \text{ for }i\geq 1 \text{, and }\, \Omega^0 M=M .
\]
The global dimension of $A$ is 
$$\gldim A=\sup\{\pdim M\mid M\in\mod A\},$$
which is infinite if the supremum is.

For modules $M,N$ the group $\Ext_A^i(M,N)$ is the $i$-th cohomology of the complex $\Hom_A(P_\bullet(M),N)$, where $P_\bullet(M)$ is any projective resolution of $M$, therefore, $\pdim M\leq i$ if and only if $\Ext_A^{i+1}(M,Y)=0$ for every module $Y$. It is a $K$-vector space, contravariant in $M$, covariant in $N$, additive in both variables, and $\Ext_A^0(M,N)=\Hom_A(M,N)$. In particular,  $\Ext_A^1(M,N)$ relates to the equivalence classes of short exact sequences $0\to N\to L\to M\to0$ and the class of such a sequence is zero precisely when it splits. Additionally every short exact sequence $0\to L_1\to L_2\to L_3\to 0$
induces long exact sequences
$$0\to \Hom_A(M,L_1)\to\Hom_A(M,L_2)\to \Hom_A (M,L_3)\to \Ext_A^1(M,L_1)\to \cdots$$
and
$$0\to \Hom_A(L_3,M)\to\Hom_A(L_2,M)\to \Hom_A (L_1,M)\to \Ext_A^1(L_3, M)\to \cdots$$
for any $A$-module $M$. Syzygies allow dimension shifting
$$\Ext_A^{i+1}(M,N)\cong\Ext_A^1(\Omega^i M,N)$$
for $i\geq 0$ and if $S$ is a simple module, then
$$\Ext_A^{i}(M,S)\cong\Hom_A(\Omega^i M,S)$$
for $i\geq 0$.

A helpful fact for the calculation of $\Ext$-groups is that for any $1\leq i\leq n$ evaluation at $e_i$ gives
\[
 \Hom_A(e_iA,M)\cong Me_i
\]
and the functor $M\mapsto Me_i$ is exact.

\subsection{Selforthogonal algebras}
Before we prove the first main result of this article, we will collect some important results and recall some definitions related to selforthogonal algebras.

\begin{definition}
    An $A$-module $M$ is called \emph{selforthogonal} if $\Ext_{A}^i(M,M)=0$ for all $i > 0$.
\end{definition}

\begin{example}\label{example:selforthogonal:modules}
    \begin{itemize}
    
        \item[(i)] Any projective module is selforthogonal.
        \item[(ii)] Any injective module is selforthogonal.
        \item[(iii)] Consider $A=KQ$ where $Q$ is given by 
        \begin{equation*}
            Q: 1 \xrightarrow{a} 2.
        \end{equation*}
        We claim that the simple module $S(1)$ is selforthogonal. Indeed, its minimal projective resolution is given by 
        \[\begin{tikzcd}
        	0 && {P(2)} && {P(1)} && {S(1)} && 0 \\
        	&&& {S(2)=P(2)}
        	\arrow[from=1-1, to=1-3]
        	\arrow[from=1-3, to=1-5]
        	\arrow[two heads, from=1-3, to=2-4]
        	\arrow[from=1-5, to=1-7]
        	\arrow[from=1-7, to=1-9]
        	\arrow[hook, from=2-4, to=1-5]
        \end{tikzcd}\]
        Because $S(1)$ is a simple module, $\Ext_A^1(S(1),S(1))\cong\Hom_A(\Omega(S(1)),S(1))=\Hom_A(S(2),S(1))=0\,.$
        All higher Ext-groups vanish automatically.
        \item[(iv)] Consider $A=KQ/I$ where $Q$ is given by 
        \[\begin{tikzcd}[sep=scriptsize]
            1 \ar["a", loop right, myloop]
        \end{tikzcd}\]
        and $I=\langle a^2 \rangle$. Then $S(1)$ is not selforthogonal. Indeed, its syzygy is $\Omega(S(1))=S(1)$ and $\Ext_A^1(S(1),S(1))\cong\Hom_A(\Omega(S(1)),S(1))=\Hom_A(S(1),S(1))\cong K$.
    \end{itemize}
\end{example}

\begin{definition}
    A finite-dimensional algebra $A$ is called \emph{selforthogonal} if every indecomposable $A$-module is selforthogonal.
\end{definition}

\begin{example}
        The algebra $A=KQ$ where $Q$ is given by 
        \begin{equation*}
            Q: 1 \xrightarrow{a} 2
        \end{equation*}
        as above is selforthogonal. This follows directly from part (i) and (ii) of Example \ref{example:selforthogonal:modules}.
\end{example}

Note that the definition of selforthogonal algebras only requires indecomposable modules to be selforthogonal. This does not imply that all modules are selforthogonal as the following example shows:

\begin{example}
    The algebra $A=KQ$ where $Q$ is given by 
        \begin{equation*}
            Q: 1 \xrightarrow{a} 2
        \end{equation*}
        as above is selforthogonal. However, the module $M=S(1) \oplus S(2)$ is not selforthogonal. Indeed,
        \begin{equation*}
            \Ext_A^1(M,M) \cong \Ext_A^1(S(1),S(1)) \oplus \Ext_A^1(S(1),S(2)) \oplus \Ext_A^1(S(2),S(1)) \oplus \Ext_A^1(S(2),S(2)),
        \end{equation*}
        where $\Ext_A^1(S(1),S(2))$ is nonzero since the following extension is non-split
        \begin{equation*}
            0 \rightarrow S(2) \rightarrow P(1) \rightarrow S(1) \rightarrow 0.
        \end{equation*}
\end{example}

Closely related to selforthogonal algebras is the class of representation-directed algebras. We recall the most important definitions and statements, for more detail we refer to \cite[Chapter IX]{ASS}. Recall that a \emph{path} in $\mod A$ is a sequence
\begin{equation*}
    M_0 \xrightarrow{f_1} M_1 \xrightarrow{f_2} M_2 \rightarrow \cdots \rightarrow M_{t-1} \xrightarrow{f_t} M_t
\end{equation*}
of nonzero nonisomorphisms $f_1, \dots, f_t$ between indecomposable $A$-modules $M_0, M_1, \dots, M_t$ with $t \geq 1$. This is called a \emph{cycle} if $M_0$ is isomorphic to $M_t$. An indecomposable $A$-module that lies on no cycle in $\mod A$ is called a \emph{directing module}.

\begin{definition}
    A finite-dimensional algebra is called \emph{representation-directed} if every indecomposable $A$-module is directing.
\end{definition}

Note that any representation-directed algebra is acyclic. The converse is not true as the following example shows:

\begin{example}
    \begin{itemize}
        \item [(i)] The algebra $KQ$ where $Q$ is given by 
        \[\begin{tikzcd}
        	1 & 2
        	\arrow["a", shift left, from=1-1, to=1-2]
        	\arrow["b"', shift right, from=1-1, to=1-2]
        \end{tikzcd}\]
        is representation-infinite so in particular not representation directed.
        \item[(ii)] The algebra $A=KQ$ where $Q$ is given by 
        \begin{equation*}
            Q: 1 \xrightarrow{a} 2
        \end{equation*}
        is representation directed.
        \item[(iii)] Consider $A=KQ/I$ where $Q$ is given by
        \[\begin{tikzcd}[sep=scriptsize]
        	0 & 1 \\
        	3 & 2
        	\arrow["a", from=1-1, to=1-2]
        	\arrow["b", from=1-2, to=2-2]
        	\arrow["d", from=2-1, to=1-1]
        	\arrow["c", from=2-2, to=2-1]
        \end{tikzcd}\]
        and $I=J^3$ is generated by all paths of length at least three.
        This algebra is not representation directed, since we can find the following cycle of non-isomorphisms:
        \begin{equation*}
            P(0) \rightarrow P(3) \rightarrow P(2) \rightarrow P(1) \rightarrow P(0)
        \end{equation*}
    \end{itemize}
\end{example}

The following result is well-known:

\begin{proposition}\cite[Chapter~IX, Proposition~1.4]{ASS}
    Let $A$ be an algebra and $M$ be a directing indecomposable $A$-module. Then $\Ext_A^i(M,M)=0$ for all $i \geq 1$. In particular, every representation-directed algebra is selforthogonal.
\end{proposition}

Moreover, the following two statements will be useful to prove the first main theorem:

\begin{lemma}
    There are only finitely many indecomposable modules $M$ with $\Ext_A^1(M,M)=0$ of a given dimension $n=\dim_K M$.
\end{lemma}

\begin{proof}
    This is a consequence of Voigt's Lemma; for a proof see for example \cite[Lemma 4.2]{P}.
\end{proof}

\begin{theorem}[\cite{Bau,Bon,Ri}]
    Let $K$ be algebraically closed. Then the second Brauer-Thrall conjecture is true, i.e. for a $K$-algebra $A$ of infinite representation type there are infinitely many positive integers $n_i$ such that there are infinitely many indecomposable $A$-modules of dimension $n_i$.
\end{theorem}

\section{Representation-finiteness and finite global dimension}
We have now recollected all tools to prove the first main theorem:

\begin{theorem} \label{maintheorem1}
Let $A$ be a selforthogonal algebra. Then $A$ is representation-finite and of finite global dimension.
\end{theorem}
\begin{proof}
Assume that $A$ is selforthogonal and representation-infinite. Then there would be a natural number $r$ such that there are infinitely many indecomposable $A$-modules of dimension $r$ by the second Brauer-Thrall conjecture. But since $A$ is selforthogonal all of these modules $M$ satisfy $\Ext_A^1(M,M)=0$ and this contradicts Voigt's Lemma. Thus $A$ has to be representation-finite.

Now we show that $A$ also has finite global dimension. Assume to the contrary that $A$ is a representation-finite algebra of infinite global dimension that is selforthogonal. We will lead this to a contradiction.

Since $A$ is representation-finite, there is an indecomposable non-projective $A$-module $M$ of infinite projective dimension; otherwise the projective dimensions of all indecomposable modules would have a finite maximum, and $A$ would have finite global dimension.

For $i\geq 0$, let $\omega_i(M)$ be the finite set of indecomposable non-projective direct summands, up to isomorphisms, occurring in some $\Omega^k(M)$ with $k\geq i$. The sets $\mathcal \omega_i(M)$ form a decreasing sequence $\omega_1(M)\supseteq \omega_2(M)\supseteq \dots$, hence there is a natural number $n$ such that $\omega(M):= \omega_n(M) = \omega_i (M)$ for all $i\geq n$. As $A$ is representation-finite and $M$ has infinite projective dimension, $\omega(M)$ is non-empty.

Then at least one $N_1\in\omega(M)$ has infinite projective dimension and either $N_1$ is a direct summand of some $\Omega^l(N_1)$ or $\omega(N_1)\subseteq \omega(M)\backslash \{N_1\}$. Now we can repeat this for some $N_2\in \omega(N_1)$ with infinite projective dimension but since we cannot get an infinite sequence $\omega(M)\supsetneq \omega(N_1) \supsetneq \omega(N_2) \dots$ there must come a module $N:=N_k$ that is a direct summand of one of its syzygies $\Omega^l(N)$.

% For $i \geq 0$, let $\mathcal S_i$ be the finite set of isomorphism classes of indecomposable non-projective direct summands occurring in some $\Omega^k(M)$ with $k \geq i$.
% The sets $\mathcal S_i$ form a decreasing sequence, hence there is a natural number $n$ such that $\mathcal S_i=\mathcal S_n$ for all $i\geq n$.
% Let $X=\{N_1,\ldots,N_s\}$ be a set of representatives of $\mathcal S_n$.
% As $A$ is representation-finite and $M$ has infinite projective dimension, $X$ is non-empty.
% Then at least one of the $N_i$, let us say $N_1$ after renumbering the list, has an infinite minimal projective resolution such that $N_1$ is a direct summand of $\Omega^l(N_1)$ for some $l\geq 1$.
% Indeed, consider the layered directed graph whose vertices in level $j$ are the indecomposable non-projective direct summands of $\Omega^{n+j}(M)$, and where an edge $U\to V$ means that $V$ is a direct summand of $\Omega(U)$.
% Since syzygies are additive on direct sums, each vertex in level $j+1$ has a predecessor in level $j$; since $M$ has infinite projective dimension, every level is non-empty.
% By K\"onig's lemma there is an infinite path.
% All vertices on this path belong to the finite set $X$, so some isomorphism class repeats; if it repeats after $l\geq 1$ steps, then the corresponding module, denoted $N_1$, is a direct summand of $\Omega^l(N_1)$. Iterating shows that $N_1$ has infinite projective dimension.

So let $\Omega^l(N)=N\oplus Y$ for some $A$-module $Y$ and denote by $\operatorname{pr}:\Omega^l(N)\rightarrow N$ the projection onto the direct summand $N$.
Let
\[\begin{tikzcd}[sep=small]
	\cdots && {P_{l+1}(N)} && {P_l(N)} && {P_{l-1}(N)} && \cdots && {P_0(N)} && N && 0 \\
	&&&&& {\Omega^l(N)}
	\arrow[from=1-1, to=1-3]
	\arrow["{d_{l+1}}", from=1-3, to=1-5]
	\arrow["{d_l}", from=1-5, to=1-7]
	\arrow["{\widehat d_l}"', two heads, from=1-5, to=2-6]
	\arrow["{d_{l-1}}", from=1-7, to=1-9]
	\arrow[from=1-9, to=1-11]
	\arrow["{d_0}", from=1-11, to=1-13]
	\arrow[from=1-13, to=1-15]
	\arrow["j"', hook, from=2-6, to=1-7]
\end{tikzcd}\]
be a minimal projective resolution of $N$.
Let $\widehat d_l:P_l(N)\rightarrow \Omega^l(N)$ be $d_l$ with its range restricted to its image $\Omega^l(N)$ (thus $\widehat d_l$ is the projective cover of $\Omega^l(N)$) and define the map $t:P_l(N)\rightarrow N$ as the composition 
$$t:=\operatorname{pr}\circ \widehat d_l:P_l(N)\xrightarrow{\widehat d_l}\Omega^l(N)\xrightarrow{\operatorname{pr}}N \ .$$
By definition we have $t\circ d_{l+1}=0$ and thus $t\in \ker \Hom_A(d_{l+1},N)$.
Since $\Ext_A^l(N,N)=\ker \Hom_A(d_{l+1},N)/\im \Hom_A(d_l,N)$, $t$ represents an element $[t]\in \Ext_A^l(N,N)$.

We want to show that this element $[t]$ is non-zero, which will finish the proof since then we found an indecomposable module $N$ with $\Ext_A^l(N,N)\neq 0$ and therefore a non-selforthogonal module contradicting our assumptions.

So assume $[t]=0$, which is equivalent to $t\in \im \Hom_A(d_l,N)$ or equivalently $t=h\circ d_l$ for some map $h:P_{l-1}(N)\rightarrow N$.
Let $j:\Omega^l(N)\rightarrow P_{l-1}(N)$ be the natural inclusion, thus $d_l=j\circ \widehat d_l$. 
\[\begin{tikzcd}
	& {\Omega^l(N)} & \\
	{P_l(N)} && N \\
	& {P_{l-1}(N)}
	\arrow["{\operatorname{pr}}", from=1-2, to=2-3]
	\arrow["j"{description}, hook, from=1-2, to=3-2]
	\arrow["{\widehat d_l}", from=2-1, to=1-2]
	\arrow["{d_l}"', from=2-1, to=3-2]
	\arrow["h"', from=3-2, to=2-3]
\end{tikzcd}\]
Let $i:N\rightarrow \Omega^l(N)$ be the inclusion of the direct summand $N$ and we define the inclusion $\operatorname{inc}:=j\circ i:N\rightarrow P_{l-1}(N)$.
From $h\circ d_l=t=\operatorname{pr}\circ\widehat d_l$ we get $(h\circ j-\operatorname{pr})\circ\widehat d_l=0$; since $\widehat d_l$ is surjective, $h \circ j=\operatorname{pr}$.
Consequently $h\circ \operatorname{inc}=h\circ j\circ i=\operatorname{pr}\circ i=\id_{N}$.
This means that $\operatorname{inc}$ splits and $N$ is a direct summand of $P_{l-1}(N)$. But then $N$ would be a projective module, which disagrees with its projective dimension being infinite.

% But, by minimality of the projective resolution, $\Omega^l(N)=\im d_l\subseteq \rad P_{l-1}$.
% Thus the non-zero direct summand $\operatorname{inc}(N)$ of $P_{l-1}$ is contained in $\rad P_{l-1}$, which is impossible by Nakayama's lemma.

This contradiction shows that $[t]\neq 0$ and hence $\Ext_A^l(N,N)\neq 0$, contrary to the selforthogonality of $A$.
Therefore $A$ has finite global dimension.
\end{proof}

\section{Selforthogonal Nakayama Algebras}

\subsection{Preliminaries of Nakayama algebras}
 An algebra $A$ is called \emph{Nakayama algebra} if every indecomposable left or right module is uniserial. A Nakayama algebra $A$ is uniquely determined by the length $c_i$ of the indecomposable projective module $e_iA$. The sequence $[c_0,c_1, \dots, c_{n-1}]$ is called the \emph{Kupisch series} for $A$. One can show the following inequalities:
 \begin{alignat*}{2}
     c_{i+1} &\geq c_i-1 &\text{ for all } 0 \leq i \leq n-2, \\
     c_0 &\geq c_{n-1}-1\\
     c_i &\geq 1 &\text{ for all } 0 \leq i \leq n-1.
 \end{alignat*}
 Dually, there is the notion of a \emph{coKupisch series} $[d_0, \dots, d_{n-1}]$ where $d_i$ is the length of the indecomposable injective module $D(Ae_i)$. These also uniquely determine Nakayama algebras.
 For a Nakayama algebra $A=KQ/I$ with Kupisch series $[c_0, \dots, c_{n-1}]$, every indecomposable module is isomorphic to $e_iA/e_iJ^k$, where $0 \leq i \leq n-1$ and $1 \leq k \leq c_i$. Note that in this notation the indecomposable projective modules are given by $e_i A= e_i A /e_i J^{c_i}$ for $0 \leq i \leq n-1$. From now on, we use a slightly different notation, by setting $m \coloneq i+k$ for a module $e_iA/e_iJ^k$ and denoting it by 
    \[\module{i}{m}, \]
that is \[\module{i}{m} \cong e_i A / e_i J^{m-i}.\] Note, that in this notation instead of giving top $i$ and length of the module $k$, we replace the length by giving the socle $m-1$. Moreover, let us define two functions $\psi(i) \coloneq i - d_i$ (resp. $\gamma(i)\coloneq i + c_i$) where  $[c_0, \dots, c_{n-1}]$ is the Kupisch series and $[d_0, \dots, d_{n-1}]$ the coKupisch series. In our new notation, the indecomposable projective modules are given by
\[\module{i}{\gamma(i)}\]
With our change of notation, we obtain the following formula for minimal projective resolutions:
\begin{equation*}
    \begin{tikzcd}[sep=tiny]
	\dots && \begin{array}{c} \module{m}{\gamma(m)} \end{array} && \begin{array}{c}\module{i}{\gamma(i)} \end{array} & \begin{array}{c} \module{i}{m} \end{array} & 0 \\
	& \begin{array}{c} \module{\gamma(i)}{\gamma(m)} \end{array} && \begin{array}{c} \module{m}{\gamma(i)} \end{array}
	\arrow[from=1-1, to=1-3]
	\arrow[from=1-1, to=2-2]
	\arrow[from=1-3, to=1-5]
	\arrow[from=1-3, to=2-4]
	\arrow[from=1-5, to=1-6]
	\arrow[from=1-6, to=1-7]
	\arrow[from=2-2, to=1-3]
	\arrow[from=2-4, to=1-5]
\end{tikzcd}
\end{equation*}
We therefore obtain the following nice description of the syzygies:

\begin{proposition}\label{syzygy formula}
    For an $A$-module $M=\module{i}{m}$ we obtain the following description of the syzygies when they are non-zero:
    \begin{equation*}
    \Omega^j\module{i}{m} = \begin{cases}
        \module{\gamma^k(i)}{\gamma^k(m)} &\text{ if } j=2k \\
        \module{\gamma^{k-1}(m)}{\gamma^{k}(i)} &\text{ if } j=2k-1
    \end{cases}
\end{equation*}
    In particular, $\topm P_{2q}(M)=S({\gamma^q(i)})$ and $\topm P_{2q+1}(M)=S({\gamma^q(m)})$. Here $P_r(M)$ denotes the projective cover of $\Omega^rM$, so this is a term of the resolution of $M$.
\end{proposition}

\subsection{Resolution quivers}
To introduce the \emph{resolution quiver} $R(A)$ of a Nakayama algebra $A$, we need the following action on the simple modules $S(1), \dots, S(n)$ of $A$:
Let $\widetilde\tau(S)=\tau S$ for each nonprojective simple $S$.
If $A$ has a projective simple, let $S_{\mathrm{inj}}$ be its unique
simple injective module and put $\widetilde\tau(S)=S_{\mathrm{inj}}$
for that projective simple. Define
$\gamma S=\widetilde\tau\soc P(S)$, as in \cite{Sh}.
Here $\tau$ denotes the Auslander-Reiten translate and $P(S)$ denotes the projective cover of the simple module $S$. This action is denoted by the same letter $\gamma$ as the function
\begin{align*}
    \gamma : \mathbb{Z} &\rightarrow \mathbb{Z} \\
    i &\mapsto i+c_i
\end{align*}
which was defined above using the Kupisch series $[c_0, \dots, c_{n-1}]$. The reason for this is the following observation: Consider instead the modified function
\begin{align*}
    \overline{\gamma} : \mathbb{Z}/n\mathbb{Z} &\rightarrow \mathbb{Z}/n\mathbb{Z} \\
    i &\mapsto i+c_i (\mod n).
\end{align*}
Then we have
\begin{equation}
    \gamma S(i) =S({\overline{\gamma}(i)}).
\end{equation}
Using the $\gamma$-function, \cite{Ri2} defines the \emph{resolution quiver} $R(A)$ associated with a Nakayama algebra $A$ as the quiver which has as vertices the simple $A$-modules and for any simple module $S$, there is an arrow $S \rightarrow \gamma S$.

The inequalities of the Kupisch series imply, $\gamma$ is a non-decreasing function and $x<\gamma(x)$ for any $x\in \Z$.

\begin{example}\label{ex: 2,3}
    The Kupisch series $[2,3,2,3]$ determines a Nakayama algebra $A=KQ/I$ with quiver 
    \[Q=\begin{tikzcd}
        & 0 & \\
        3 && 1 \\
        & 2
        \arrow[""{name=0, anchor=center, inner sep=0}, from=1-2, to=2-3]
        \arrow[""{name=1, anchor=center, inner sep=0}, from=2-1, to=1-2]
        \arrow[""{name=2, anchor=center, inner sep=0}, from=2-3, to=3-2]
        \arrow[""{name=3, anchor=center, inner sep=0}, from=3-2, to=2-1]
        \arrow[shift left=1, bend right, dotted, no head, 
               shorten >=2pt, shorten <=2pt, from=0, to=2]
        \arrow[shift right=1, bend left, dotted, no head, 
               shorten >=2pt, shorten <=2pt, from=1, to=3]
    \end{tikzcd}\]
    and resolution quiver
    \[R(A)=\begin{tikzcd}
    	& 0 & \\
    	3 && 1 \\
    	& 2
    	\arrow[shift left, from=1-2, to=3-2]
    	\arrow[from=2-1, to=3-2]
    	\arrow[from=2-3, to=1-2]
    	\arrow[shift left, from=3-2, to=1-2]
    \end{tikzcd}\ .\]
\end{example}

Moreover, as observed in \cite{Ri2} any connected component of the resolution quiver has a unique cycle. This follows since at every vertex precisely one arrow starts and thus in every component the number of arrows equals the number of vertices.

In \cite{Sh}, Shen associates to each such cycle a \emph{weight} as follows: Given a cycle $C$ assume that the vertices of $C$ are $S({i_1}), \dots, S({i_m})$. Then the \emph{weight} of $C$ is defined to be 
\begin{equation}
    w(C)=\frac{\sum_{k=1}^m c_
    {i_k}}{n}\ ,
\end{equation}
where $n$ is the number of simple modules in $A$ and $c_{i_k}$ is the length of the projective cover of $S({i_k})$. As proven in \cite[Proposition 1.1]{Sh}, for a connected Nakayama algebra all cycles in the resolution quiver are of the same size and the same weight. It follows by \cite[Proposition 1.3]{Sh} that in the case of $\gldim(A)<\infty$, there is a unique cycle in the resolution quiver which has weight $1$. We will assume $A$ has finite global dimension since, according to the previous section, this is already true for all selforthogonal algebras.

\subsection{Cyclic vertices}
From now on, we will assume $A$ has finite global dimension, since by the previous section, this is already true for all selforthogonal algebras. Therefore, there is a unique cycle in the resolution quiver which has weight $1$. Denote by $p$ the length of this unique cycle. Moreover, for $z\in \Z$ we denote by $[z]_n$ the smallest positive integer residue of $x$ modulo $n$. The first useful observation is the following, describing the $\gamma$-action on vertices in the unique cycle:

\begin{lemma}\label{cycle steps}
    Let $C$ be the cycle in $R(A)$ and $v_0\in \Z$ a representative of some cycle vertex $[v_0]_n\in C$. Then 
    $$v_0 < \gamma(v_0) < \dots <\gamma^i (v_0) < \dots < \gamma^p (v_0)= v_0 + n\ .$$
\end{lemma}

\begin{proof}
    For any $0\leq r < p,$ 
    $$\gamma^{r+1}(v_0)-\gamma^r(v_0) = \gamma^r(v_0)+ c_{[\gamma^r(v_0)]_n} - \gamma^r (v_0) = c_{[\gamma^r(v_0)]_n} \geq 1\ ,$$ 
    making the sequence strictly increasing. 
    
    By the definition of the resolution quiver, $C=\left\{[\gamma^r(v_0)]_n \mid 0\leq r< p\right\}$, and therefore the sum of their corresponding numbers in the Kupisch series divided by $n$ is the weight of $C$.
    \[\begin{aligned}
        \gamma^p(v_0)-v_0
        &=\sum_{r=0}^{p-1}\left(\gamma^{r+1}(v_0)-\gamma^r(v_0) \right)=\sum_{r=0}^{p-1}c_{[\gamma^r(v_0)]_n}=\sum_{i\in C}c_i\\
        &=n\left(\frac1n\sum_{i\in C}c_i\right)=n\cdot w(C) = n,
    \end{aligned}\]
    where the last step uses that $w(C)=1$.
\end{proof}

Moreover, we have a modified statement for vertices not lying on the unique cycle in the resolution quiver:

\begin{lemma}\label{non-cycle steps}
    For any $x\in \Z$, if $0\leq q < p$, then $\gamma^q (x)<x + n$.
    Meaning, even if a vertex is not in $C$, there are at least $p$ steps needed to do a full turn around $A$.
\end{lemma}

\begin{proof}
    Let $v_0\in \Z$ be a representative of some cycle vertex such that $v_0\leq x < v_0 + n$. Using the previous lemma, there exists some $0\leq i<p$ with $\gamma^i(v_0)\leq x< \gamma^{i+1} (v_0)$. Without loss of generality, we can assume $i=0$, since all the $\gamma^i(v_0)$ are representatives of some cycle vertex. If $x=v_0$, the statement is true by the previous lemma.

    Otherwise, we can apply the non-decreasing function $\gamma^q$ to the second inequality and get:
    $$\gamma^q(x)\leq \gamma^{q+1}(v_0) \leq \gamma^p(v_0)=v_0+n<x+n$$
\end{proof}

From now on, let $b_0, \dots, b_p$ be representatives of the unique cycle $C$ which can be ordered in a way that $b_i=\gamma(b_{i-1})$ for all $1 \leq i \leq p$. Then Lemma \ref{cycle steps} implies that 
\begin{equation*}
    b_0 < b_1 < \cdots <b_p=b_0 + n.
\end{equation*}
The following gives a nice description of the magnitude in terms of the cycle in the resolution quiver.
It is a special case of \cite[Theorem 2.2]{SW}.

\begin{lemma}\label{Mag is cycle length}
    $\Mag(A)$ is equal to $p$, the length of the cycle $C$ of $R(A)$.
\end{lemma}

\begin{proof}
    Using the notation above, the intervals $[b_j,b_{j+1})$ where $0 \leq j <p$ partition the interval $[b_0, b_0+n)$. In particular, for $0 \leq j < p$ the composition factors of each projective module $P({b_j})$ correspond exactly to the simple modules associated to the integers in $[b_j,b_{j+1})$. Let $v$ be the row vector having entry one at $b_0, \dots, b_p$ and zero elsewhere. By above observation, we have exactly
    \begin{equation*}
        v C_A = \boldsymbol{1}^T \iff v =\boldsymbol{1}^TC_A^{-1}.
    \end{equation*}
    Therefore,
    \begin{equation}
        \Mag(A)=\boldsymbol{1}^TC_A^{-1}\boldsymbol{1}=v\boldsymbol{1}=p.
    \end{equation}
\end{proof}

Moreover, it is enough to consider the modules which have as a top a vertex lying in the cycle of the resolution quiver when computing global dimensions. 

\begin{lemma}\label{global dim cyclic vertices}
    With the notation above,
    \begin{equation*}
        \gldim(A)=\max\{\pdim \module{b_j}{x} \mid 0 \leq j <p, b_j < x \leq b_{j+1} \} \eqcolon d.
    \end{equation*}
\end{lemma}

\begin{proof}
    Every listed module of the form $\module{b_j}{x}$ where $b_j < x \leq b_{j+1}$ is a quotient of the corresponding projective module $P({b_j})=\module{b_j}{b_{j+1}}$, so in particular an $A$-module. Of course, $d \leq \gldim (A)$.

    To show the other inequality, we show that every simple module has projective dimension at most $d$ which implies that $\gldim A\leq d$. For this, fix $j$ and put $U_y=M(b_{j},y)$ for $b_j \leq y \leq b_{j+1}$. Note that $U_{b_j}=0$. For $b_j \leq i < b_{j+1}$, the last composition factor of $U_{i+1}$ is its simple socle $S(i)$. Removing it gives the exact sequence
    \begin{equation}
    %\label{Ui sequence}
        0 \rightarrow S(i) \rightarrow U_{i+1} \rightarrow U_i \rightarrow 0.
    \end{equation}   
    % We distinguish between two cases:
    % \begin{enumerate}
    %     \item If $i=b_j$, this says $S_i=U_{i+1}=\module{b_j}{i+1}$, so $\pdim S_i \leq d$.
    %     \item For $i > b_j$, we obtain
    %     \begin{equation}
    %         \pdim S_i \leq \max \{\pdim U_{i+1}, \pdim U_i -1 \} \leq d.
    %     \end{equation}
    %     The second inequality is clear since $U_i=\module{b_j}{i}$ and $U_{i+1}=\module{b_j}{i+1}$. For the first inequality, one needs to apply $\Hom_A(-,N)$ to \eqref{Ui sequence} for any $A$-module $N$. For any such module $N$, one obtains the following parts of a long exact sequence
    %     \begin{equation}
    %         \label{ext Ui}
    %         \cdots \rightarrow \Ext_A^r(U_{i+1},N) \rightarrow \Ext_A^r(S_i,N) \rightarrow \Ext_A^{r+1}(U_{i},N) \rightarrow \cdots.
    %     \end{equation}
    %     If $r > \max \{\pdim U_{i+1}, \pdim U_i -1 \}$ both the group on the left and the group on the right in \eqref{ext Ui} vanish, so also the middle term. Then \eqref{pdim via Ext} gives the first inequality. Note that if $d=0$ the sequence splits because $U_i$ is projective, so $S_i$ is projective as well.
    % \end{enumerate}
    By \cite[\href{https://stacks.math.columbia.edu/tag/065S}{Lemma 10.109.9}]{SP}, this exact sequence implies $\pdim S(i)\leq \max\{\pdim U_{i+1},\pdim U_i -1\}$.
    The lemma follows since every simple appears as the socle of one of the $U_i$ when running over all intervals $[b_j, b_{j+1})$.
\end{proof}

\subsection{Projective modules and syzygies}
\label{observation}
The following two lemmas give information about vanishing of syzygies and the projective resolution of modules. They will be useful for the main theorem because of the following observation: For any $r\geq1$, the projective resolution of $M$ is pieced together by short exact sequences of the form
\[
 0\longrightarrow\Omega^rM\xrightarrow{\iota}P_{r-1}(M)
 \longrightarrow\Omega^{r-1}M\longrightarrow0.
\]
Applying $\Hom_A(-,M)$ to these and using
$\Ext_A^1(P_{r-1}(M),M)=0$ gives
\[
 \Hom_A(P_{r-1}(M),M)\longrightarrow\Hom_A(\Omega^rM,M)
 \longrightarrow\Ext_A^1(\Omega^{r-1}M,M)\longrightarrow0.
\]
Note that the last term of this sequence is identified with
$\Ext_A^r(M,M)$ since we have in general that $\Ext_A^1(\Omega^r(X),Y) \cong \Ext_A^{1+r}(X,Y)$ for all $A$-modules $X,Y$. Therefore
\begin{equation}\label{eq:ext}
 \Ext_A^r(M,M)\cong
 \Coker\bigl(\Hom_A(P_{r-1}(M),M)\xrightarrow{\text{restriction}}\Hom_A(\Omega^rM,M)\bigr).
\end{equation}
In particular, if $\Hom_A(P_{r-1}(M),M)=0$, then
\[
 \Ext_A^r(M,M)\cong\Hom_A(\Omega^rM,M).
\]
Thus any nonzero map $\Omega^rM\to M$ gives a nonzero self-extension
under this hypothesis. On the other hand, if $\Hom_A(P_r(M),M)=0$,
then $\Ext_A^r(M,M)=0$, because the degree-$r$ term of the complex
$\Hom_A(P_\bullet(M),M)$ is zero. The first lemma gives information about the syzygies of particular modules.

\begin{lemma}
    \label{syzygy survives}
    If $M=\module{i}{m}$ is a nonzero indecomposable module, $q$ a nonnegative integer and 
    \begin{equation}
        \gamma^q(i)<\gamma^q(m) <\gamma^{q+1}(i)
    \end{equation} 
    then $\Omega^rM \neq 0$ for all $0 \leq r \leq 2q+1$.
\end{lemma}

\begin{proof}
Suppose that $t$ is the first index with $\Omega^tM=0$ and that
$1\leq t\leq2q+1$. If $t=2k$, then the interval formula (Proposition \ref{syzygy formula}) at this first
zero term gives $\gamma^k(i)=\gamma^k(m)$. Applying $\gamma^{q-k}$
contradicts $\gamma^q(i)<\gamma^q(m)$.
If $t=2k-1$, it gives $\gamma^{k-1}(m)=\gamma^k(i)$.
Applying $\gamma^{q-k+1}$ contradicts
$\gamma^q(m)<\gamma^{q+1}(i)$. Therefore no such first zero term
exists, proving that $\Omega^rM\ne0$ for $0\leq r\leq2q+1$.
\end{proof}

The next lemma is useful because of the observation at the beginning of this subsection:

\begin{lemma}\label{Hom-spaces vanish}
    Let $M$ be an indecomposable $A$-module. Then
    $$\Hom (P_r(M),M) = 0$$
    for all $0<r<2p-1.$
    If $\pdim M = 2p-1$, then also $\Hom_A(P_{2p-1}(M),M)=0\ .$
\end{lemma}

\begin{proof}
    We know there exist some $0\leq i\leq n-1$ and $i\leq m\leq \gamma(i)$ such that $M\cong\module{i}{m}$. If $i=m$, then $M=0$, so it is enough to look at $i<m$. Without loss of generality, we can assume $i=0$, by permuting the names of the idempotents.

    \emph{The even case.} If $r=2q$ is even, then $\top P_r(M)= S({\gamma^q (i)})$ with $0<q<p$, by Proposition \ref{syzygy formula}. Lemma \ref{non-cycle steps} implies $m\leq \gamma(i)\leq \gamma^q(i)< i+n$, meaning $\top P_r(M)$ does not appear in $M$ and there is no homomorphism from $\top P_r(M)$ to $M$.
    
    \emph{The odd case.} If $r=2q+1$ is odd, then $\top P_r(M)= S({\gamma^q (m)})$ with $0\leq q<p-1$, by Proposition \ref{syzygy formula}. We know $m\leq \gamma (i)$. Applying $\gamma^q$, a non-decreasing map, to this inequality, $\gamma^q(m)\leq \gamma^{q+1}(i)$. Lemma \ref{non-cycle steps} implies $m\leq \gamma^q(m)\leq \gamma^{q+1}(i)<i+n$ and again $\top P_r(M)$ is not a composition factor of $M$ and there is no homomorphism.

    \emph{The edge case.} For $M$ to have projective dimension $2p-1$, the syzygy $\Omega^{2p-1}(M)$ needs to already be projective. By Proposition \ref{syzygy formula}, $\Omega^{2p-1}(M)=\module{\gamma^{p-1}(m)}{\gamma^p (i)}$ and $P_{2p-1}(M)=\module{\gamma^{p-1}(m)}{\gamma^p(m)}$ and since they have to be isomorphic $\gamma^p(i)=\gamma^p(m)$. 
    Now Lemma \ref{non-cycle steps} implies that 
    $$\gamma^p(m)=\gamma^p(i)=\gamma^{p-1}(\gamma(i))<\gamma(i)+n\,.$$
    If we assume $i+n\leq \gamma^{p-1}(m)$, then $\gamma(i)+n\leq \gamma^p(m)$, which would be a contradiction. Thus,
    $$m\leq \gamma^{p-1}(m) < i+n\ .$$
    As before $\top P_r(M)=S({\gamma^{p-1}(m)})$ is not a composition factor of $M$ and there is no homomorphism.
\end{proof}

\subsection{Main theorem}

\begin{theorem}\label{theorem mag}
    Let $A$ be a connected Nakayama algebra of finite global dimension. Then $A$ is selforthogonal if and only if 
    \begin{equation*}
        \gldim(A)<2\Mag(A).
    \end{equation*}
\end{theorem}

\begin{proof}
     Suppose $\gldim (A)<2\Mag(A)$, then Lemma \ref{Mag is cycle length} implies $\gldim(A)\leq 2p-1$, where $p$ is the number of vertices in the unique cycle of $R(A)$. Let $M$ be an indecomposable $A$ module. Because of Lemma \ref{Hom-spaces vanish}, for all projective modules $P_r(M)$ with $0<r<2p-1$ in the projective resolution of M, except the projective cover of $M$, $\Hom_A(P_r(M),M)=0$. If $\pdim(M)<2p-1$, then $P_r(M)=0$ for all $r\geq 2p-1$. Otherwise, $\pdim(M)=2p-1$ implying $\Hom_A(P_{2p-1}(M),M)=0$ and $P_r(M)=0$ for all $r\geq 2p$.

    Since all of the Hom-spaces are $0$, $\Ext_A^t(M,M)=0$ for every $t>0$. Consequently, $A$ is selforthogonal.

    For the converse, suppose $\gldim(A) \geq 2p$. By Lemma \ref{global dim cyclic vertices} we can choose $U=\module{b_j}{x}$ where $0 \leq j < p$ and $b_j < x \leq b_{j+1}=\gamma(b_j)$ such that $\pdim U \geq 2p$. Without loss of generality, we can rename the vertices of $A$ such that $b_j=0$.

    Proposition \ref{syzygy formula} gives us the descriptions of the projective resolution and syzygies of $U$:
    \begin{alignat*}{2}
        \Omega^{2p-1}(U) &= \module{\gamma^{p-1}(x)}{\gamma^p(0)} 
        &&= \module{\gamma^{p-1}(x)}{n} \\
        P_{2p-1}(U) &= \module{\gamma^{p-1}(x)}{\gamma^p (x)} \\
        \Omega^{2p} (U)&= \module{\gamma^p(0)}{\gamma^p(x)}
        &&=\module{n}{\gamma^p(x)}\\
        P_{2p}(U) &= \module{\gamma^p(0)}{\gamma^{p+1}(0)} 
        &&= \module{n}{\gamma(0)+n}
    \end{alignat*}
    If $x=\gamma(0)$, then $\gamma^{p-1}(x)=\gamma^p(0)$ and $\Omega^{2p-1}(U) = 0$, which is a contradiction to $\pdim U \geq 2p$. 
    
    We get the following chain of inequalities:
    $$\underbrace{0 < x}_{=U} \stackrel{(1)}{\leq} \underbrace{\gamma^{p-1}(x)}_{=\top P_{2p-1}(U)} \stackrel{(2)}{<} \gamma^p(0)\stackrel{(3)}{=} n$$
    $(1)$ follows from the properties of $\gamma$, for $(2)$ we know $\Omega^{2p-1}(U)=\module{\gamma^{p-1}(x)}{\gamma^p(0)}\neq 0$ and $(3)$ is Lemma \ref{cycle steps}. Consequently, $\top P_{2p-1}(U)$ is not in $U$ and $\Hom_A(P_{2p-1}(U),U)=0$.

    $\Omega^{2p}(U)$ has the same top as $U$, so if $\gamma^p(x)-n\geq x$, then $\Omega^{2p}(U)$ is longer than $U$ and $\Hom_A(\Omega^{2p}(U),U)\neq 0$. By the observation in \eqref{eq:ext}, we obtain $\Ext_A^{2p}(U,U) \neq 0$.

    If $\gamma^p(x)-n < x$ then this Ext group is still zero and we instead take a look at the module $V=\module{\gamma^p(x)-n}{x}=\module{\gamma^p(x)}{x+n}$.

    Lemma \ref{syzygy survives} implies, that if we can prove \begin{equation}\label{eq:second counter example 1}
       \gamma^{2p}(x)<\gamma^p(x)+n<\gamma^{2p+1}(x)\ ,
    \end{equation}
    then $\Omega^r(V)\neq 0$ for all $0\leq r\leq 2p+1$. For the first inequality, we apply the non-decreasing function $\gamma^p$ applied to $\gamma^p(x)<x+n$. Equality is not possible, because then $\gamma^p(x)$ would be a cycle vertex. But $n<\gamma^p(x)$, since $\Omega^{2p}(U)\neq 0$, and $\gamma^p(x)<x+n<\gamma(0)+n=\gamma(n)$, meaning $n<\gamma^p(x)<\gamma(n)$ lies between two consecutive cycle vertices. 
    For the second inequality, 
    \begin{equation} \label{eq:second counter example 2}
        \gamma^p(x)+n<x+2n<\gamma(0)+2n=\gamma^{2p+1}(0)\leq \gamma^{2p+1}(x) \ .
    \end{equation}
    Therefore, $\pdim V\geq 2p+1$ and the following projective modules and syzygies are non-zero:
     \begin{alignat*}{2}
        \Omega^{2p}(V) &= \module{\gamma^{2p}(x)}{\gamma^p(x)+n} \\
        P_{2p}(V) &= \module{\gamma^{2p}(x)}{\gamma^{2p+1} (x)} \\
        \Omega^{2p+1} (V)&= \module{\gamma^p(x)+n}{\gamma^{2p+1}(x)}&&= \module{\gamma^p(x)}{\gamma^{2p+1}(x)-n}\\
        P_{2p+1}(V) &= \module{\gamma^p(x)+n}{\gamma^{p+1}(x)+n} &&= \module{\gamma^p(x)}{\gamma^{p+1}(x)}
    \end{alignat*}
    Then $\Hom_A(P_{2p}(V),V)=0$, since 
    $$\underbrace{\gamma^p(x)<x+n}_{=V}<2n =\gamma^{2p}(0)\leq \underbrace{\gamma^{2p}(x)}_{=\top P_{2p}(V)}\stackrel{\eqref{eq:second counter example 1}}{<}\gamma^p(x)+n$$
    and
    $\Hom_A(\Omega^{2p+1}(V),V)\neq 0$ because $\top\Omega^{2p+1}(V)=\top V$ and \eqref{eq:second counter example 2} implies $$x+n<\gamma^{2p+1}(x)-n\ .$$
    By the observation in \eqref{eq:ext}, it follows that $\Ext_A^{2p+1}(V,V) \neq 0$.
    
\end{proof}
We remark that in \cite{EKM} it was shown that in a Nakayama algebra of finite global dimension, every indecomposable module $M$ satisfies $\Ext_A^1(M,M)=0$.
As a corollary of the classification of selforthogonal Nakayama algebras we can give an explicit bound of their global dimension in terms of the number of simples:

\begin{corollary}
\label{selforthogonal global dim bound}
Let $A$ be a selforthogonal Nakayama algebra with $n$ simple modules. Then the global dimension of $A$ is bounded by $n-1$.
\end{corollary}
\begin{proof}
First assume that $A$ is a linear Nakayama algebra. As any acyclic quiver algebra with $n$ simple modules has global dimension at most $n-1$, there is nothing to prove in this case. Now assume that $A$ is a cyclic Nakayama algebra. The cycle in the resolution quiver has weight one, and all $c_i\geq2$. Therefore
\[
 n=\sum_{j=0}^{p-1}c_{b_j}\geq2p=2\Mag(A).
\]
Our Theorem \ref{theorem mag} gives $\gldim A \leq n-1$.
\end{proof}
We give a small example: 
\begin{example}\label{example:2,3,2,3}
We consider the cyclic Nakayama algebra with Kupisch series $[2,3,2,3]$ from Example \ref{ex: 2,3}. It has Cartan matrix
$$C_A=\begin{pmatrix}
    1 & 1 & 0 & 0 \\
    0 & 1 & 1 & 1 \\
    0 & 0 & 1 & 1 \\
    1 & 1 & 0 & 1 
\end{pmatrix}$$ with inverse
$$C_A^{-1}=\begin{pmatrix}
    1 & -1 & 1 & 0 \\
    0 & 1 & -1 & 0 \\
    1 & 0 & 1 & -1 \\
    -1 & 0 & 0 & 1 \\
\end{pmatrix}.$$ Thus, its magnitude is $\Mag(A)=\boldsymbol{1}^TC_A^{-1}\boldsymbol{1}=2$ equal to the unique cycle length of its resolution quiver, that we have drawn in Example \ref{ex: 2,3}.
The minimal projective resolution of $S(0)$ is:
\[\begin{tikzcd}[sep=small]
	0 && {P(2)} && {P(1)} && {P(0)} && {S(0)} && 0 \\
	&&& {P(2)} && {S(1)}
	\arrow[from=1-1, to=1-3]
	\arrow[from=1-3, to=1-5]
	\arrow[two heads, from=1-3, to=2-4]
	\arrow[from=1-5, to=1-7]
	\arrow[two heads, from=1-5, to=2-6]
	\arrow[from=1-7, to=1-9]
	\arrow[from=1-9, to=1-11]
	\arrow[hook, from=2-4, to=1-5]
	\arrow[hook, from=2-6, to=1-7]
\end{tikzcd}\]
Hence, $\pdim S(0)=2$ and $\pdim S(1)=1$. By the symmetry of the quiver, $\pdim S(2)=2$, $\pdim S(3)=1$ and $\gldim A = 2 < 4 =2\Mag(A)$.

The following are all the indecomposable modules of $A$:
$$\begin{array}{r l r l}
    \module{0}{1}&=S(0) &   \module{2}{3}&=S(2)\\
    \module{0}{2}&=P(0) &   \module{2}{4}&=P(2)\\
    \module{1}{2}&=S(1) &   \module{3}{4}&=S(3)\\
    \module{1}{3}&=I(2) &   \module{3}{5}&=I(0)\\
    \module{1}{4}&=P(1)=I(3)&\module{3}{6}&=P(3)=I(1)\\
\end{array}$$
Since all projective and injective modules are selforthogonal, we only need to check the simple modules. By the projective resolution above, the syzygies of $S(0)$ are $S(1)$ and $P(2)$ and neither have $S(0)$ as top. The syzygy of $S(1)$ is $P(2)$, which does not have $S(1)$ as top. Therefore and again because of the symmetry of the quiver, all simple modules are selforthogonal and $A$ is a selforthogonal algebra.
\end{example}

\begin{example}
    The Kupisch series $[4,3,2,3]$ determines a Nakayama algebra $A$ with resolution quiver
    \[R(A)=\begin{tikzcd}
        1 & 0\ar[loop, looseness=7, out= 120, in=60,] & 2 & 3
        \arrow[from=1-1,to=1-2]
        \arrow[from=1-3,to=1-2]
        \arrow[from=1-4,to=1-3]
    \end{tikzcd}\,.\]
    The magnitude of $A$, which is equal to the cycle length of $R(A)$, is 1 but the global dimension of $A$ is bigger than 2, as we can see by the minimal projective resolution of $I(2)=\module{0}{3}$:
    \[\begin{tikzcd}[sep=small]
    	0 & {P(2)} && {P(0)} && {P(3)} && {P(0)} & {I(2)} & { 0} \\
    	&& {P(2)} && {\module{0}{2}} && {S(3)}
    	\arrow[from=1-1, to=1-2]
    	\arrow[from=1-2, to=1-4]
    	\arrow[two heads, from=1-2, to=2-3]
    	\arrow[from=1-4, to=1-6]
    	\arrow[two heads, from=1-4, to=2-5]
    	\arrow[from=1-6, to=1-8]
    	\arrow[two heads, from=1-6, to=2-7]
    	\arrow[from=1-8, to=1-9]
    	\arrow[from=1-9, to=1-10]
    	\arrow[hook, from=2-3, to=1-4]
    	\arrow[hook, from=2-5, to=1-6]
    	\arrow[hook, from=2-7, to=1-8]
    \end{tikzcd}\]
    We have chosen this module not just because it has projective dimension bigger than 2 but because it starts in the cycle vertex 0 and $\Omega^{2}(I(2))=\module{0}{2}$ is shorter than $I(2)$. Hence, $\Hom_A(\Omega^{2}(I(2)),I(2))=0$, implying $\Ext_A^2(I(2),I(2))=0$, and because $$\Ext_A^3(I(2),I(2))\cong\Coker\bigl(\Hom_A(P(0),I(2))\xrightarrow{\text{restriction}}\Hom_A(P(2),I(2))\bigr)= 0\,,$$ $I(2)$ is selforthogonal.
    In the proof of Theorem \ref{theorem mag} we therefore chose a different module $\module{\gamma(3)}{3+n}=\module{6}{7}=S(2)$, which has the following minimal projective resolution:
    \[\begin{tikzcd}[sep=small]
    	0 & {P(2)} && {P(0)} && {P(3)} && {P(2)} & {S(2)} & { 0} \\
    	&& {P(2)} && {\module{0}{2}} && {S(3)}
    	\arrow[from=1-1, to=1-2]
    	\arrow[from=1-2, to=1-4]
    	\arrow[two heads, from=1-2, to=2-3]
    	\arrow[from=1-4, to=1-6]
    	\arrow[two heads, from=1-4, to=2-5]
    	\arrow[from=1-6, to=1-8]
    	\arrow[two heads, from=1-6, to=2-7]
    	\arrow[from=1-8, to=1-9]
    	\arrow[from=1-9, to=1-10]
    	\arrow[hook, from=2-3, to=1-4]
    	\arrow[hook, from=2-5, to=1-6]
    	\arrow[hook, from=2-7, to=1-8]
    \end{tikzcd}\]
    Thus,
    $$\Ext_A^3(S(2),S(2))\cong
     \Coker\bigl(\Hom_A(P( 0),S(2)\xrightarrow{\text{restriction}}\Hom_A(P(2),S(2))\bigr)=\Hom_A(P(2),S(2))\neq 0$$
     and $A$ is not selforthogonal.
\end{example}

\section{Locally representation-directedness and the Schurian property}
The following result will be the main theorem of this section:

\begin{theorem}
    Let $A$ be a selforthogonal algebra. Then every indecomposable $A$-module is a brick. In particular, $A$ is locally representation-directed.
\end{theorem}

We first recall all necessary notions and prove some auxiliary statements.

\subsection{Locally representation-directed algebras}
Recall that similar to the notion of cycles of $A$-modules there is also the notion of an $i$-cycle of $A$-modules for each $i \in Q_0$, that is a tuple of indecomposable $A$-modules $(M_0, \dots, M_t)$ where $t \geq 1$, $M_0 \cong M_t$ and for all $j=1, \dots, t$ the set $e_i\Rad_A(M_{j-1},M_j) \neq 0$ where $\Rad_A(M_{j-1},M_j)$ denotes the set of all nonisomorphism in $\Hom_A(M_{j-1},M_j)$.

\begin{definition}
    A finite-dimensional algebra $A=KQ/I$ is called locally representation directed if for each $i \in Q_0$ there is no $i$-cycle.
\end{definition}

Every representation-directed algebra is also locally representation-directed. The converse does not hold as we will see in an example below. First, we will give an equivalent description of representation-directed algebras discovered in \cite{Dr}. For this recall the following definition:

\begin{definition}
    A nonzero module $X$ is called a \emph{brick} if $\End_A(X)$ is a division algebra. An indecomposable module which is not a brick is called a \emph{nonbrick}.
\end{definition}

Over an algebraically closed field $K$, the brick condition is equivalent to $\End_A(X)=K \id_X$. Indeed, any element $r$ of a finite-dimensional division $K$-algebra satisfies a nonzero polynomial over $K$. Factoring that polynomial into linear factors shows that a product of elements of the form $(r-\lambda \cdot 1)$ is zero. A division algebra has no zero divisors, so $r=\lambda \cdot 1$ for some $\lambda \in K$.

The following result shows how bricks are related to locally representation-directed algebras:

\begin{theorem}[\cite{Dr}]
    An algebra is locally
    representation-directed if and only if every indecomposable module
    is a brick.
\end{theorem}

Thus, to establish local representation-directedness, it suffices to
prove the brick assertion. Moreover, the following example shows that not every locally-representation directed algebra is representation-directed:

\begin{example}\label{example:loc:rep:dir}
    Consider the algebra $A=KQ/I$ where $Q$ is given by 
    \[\begin{tikzcd}
    	1 & 2
    	\arrow["a", shift left, from=1-1, to=1-2]
    	\arrow["b", shift left, from=1-2, to=1-1]
    \end{tikzcd}\]
    and $I=\langle ab,ba \rangle$. Then the indecomposable modules $P(1),P(2),S(1),S(2)$ are all bricks so the algebra is locally representation-directed. However, we have a cycle
    \begin{equation*}
        P(1) \rightarrow S(1) \rightarrow P(2) \rightarrow S(2) \rightarrow P(1),
    \end{equation*}
    showing that the algebra is not representation-directed.
\end{example}

The following auxiliary statement is well-known and will be needed in the proof of the main theorem. For readability we include the proof in this article.

\begin{lemma}\label{lem:components}
    Let $L=\bigoplus_{j=1}^r L_j$ and let
    \begin{equation*}
        0 \rightarrow L \xrightarrow{\iota} E \rightarrow T \rightarrow 0
    \end{equation*}
    represent a class $\eta \in \Ext_A^1(T,L)$. Write $\eta=(\eta_1, \dots, \eta_r)$ under the natural isomorphism
    \begin{equation*}
        \Ext_A^1(T,L) \cong \bigoplus_{j=1}^r \Ext_A^1(T,L_j).
    \end{equation*}
    If $\eta_j=0$, then $L_j$ is isomorphic to a direct summand of $E$. In particular, if $E$ is indecomposable and $T,L_1, \dots, L_r$ are nonzero, then every $\eta_j$ is nonzero.
\end{lemma}
\begin{proof}
Let $\pi_j:L\to L_j$ and $k_j:L_j\to L$ denote the canonical
projection and inclusion. Applying $\Hom_A(-,L_j)$ to the
given short exact sequence yields the exact sequence
\[
\Hom_A(E,L_j)\xrightarrow{\rho\mapsto\rho\iota}
\Hom_A(L,L_j)\xrightarrow{\delta}\Ext_A^1(T,L_j);
\]
see \cite[Appendix~A, Theorem~4.5(b), p.~428]{ASS}.
The connecting map sends a morphism to the class of the
corresponding pushout, so $\delta(\pi_j)=\eta_j$.

If $\eta_j=0$, exactness therefore gives a map
$\rho:E\to L_j$ satisfying $\rho\iota=\pi_j$. Consequently,
\[
\rho\iota k_j=\pi_jk_j=\id_{L_j}.
\]
Thus $\iota k_j$ is a split monomorphism, and hence
\[
E=\iota k_j(L_j)\oplus\ker(\rho).
\]
In particular, $L_j$ is isomorphic to a direct summand of $E$.

\end{proof}

\subsection{Nonbrick of Smallest Dimension}
This subsection describes the setup and some auxiliary statements needed for the proof of the main theorem of this subsection. Similar ideas to the ones used in this section can already be found in \cite{HU}, but instead of applying them only to selforthogonal modules, we apply them to selforthogonal algebras. The setup is the following: Suppose that $A$ has a nonbrick, and choose a nonbrick $M$ with $\dim_K M$ minimal. Denote $R=\End_A(M)$. Since $M$ is indecomposable, $R$ is local and $R/\rad R\cong K$. Since $M$ is not a brick, $\rad R\ne0$. Choose a nonzero $f\in\rad R$ of smallest possible rank, and factor it through its image:
\[
 M\xrightarrow{p}B=\im f\xrightarrow{a}M,
 \qquad f=ap.
\]
The map $f$ is nilpotent and noninvertible. This follows from the characterisation of local rings and the fact that $f\in\rad R$. Hence
$0<\dim_K B<\dim_K M$, since $f$ is nonzero and noninvertible. Moreover, denote $N=\ker(f)$ and $C=\Coker(f)$. We can make the following observations in this setup:

\begin{lemma}\label{pa zero}
    In the above setup, $B$ is an indecomposable brick and $f^2=0$. In particular, $a(B)\subseteq N$ and $N$ is nonzero.
\end{lemma}

\begin{proof}
    First, we show that $B$ is indecomposable. Suppose for contradiction that $B=B_1\oplus B_2$ with both summands nonzero, and let $e:B\to B$ be the projection onto $B_1$, followed by its inclusion. The endomorphism $aep$ of $M$ is nonzero and has rank $\dim_K B_1<\dim_K B$. It is noninvertible, hence belongs to $\rad R$, contradicting the choice of $f$. Thus $B$ is indecomposable.
    
    Its smaller dimension implies $\End_A(B)=K\id_B$ by minimality of $M$. Next, we claim that the endomorphism $pa$ of $B$ is nilpotent. Indeed, for $t\geq1$,
    \[
     (pa)^t=p f^{\,t-1}a.
    \]
    Since $f$ is nilpotent, there is $n\geq 1$ such that $f^n=0$, which implies $(pa)^{n+1}=0$. Since $\End_A(B)=K\id_B$, we obtain $pa=\lambda \cdot \id_B$ for some $\lambda \in K$. By nilpotency, $\lambda=0$. Consequently $a(B)\subseteq N=\ker(f)=\ker(p)$ and $f^2=a(pa)p=0$. In particular, $N\ne0$.
\end{proof}

We will repeatedly use the following consequence of the choice of $B$:

\begin{lemma}\label{eq:injective}
    Every nonzero map $h: B \rightarrow M$ is injective.
\end{lemma}

\begin{proof}
    Let $h$ be such a map and consider the composition $hp\in \End_A(M)$. The composition is nonzero, because $p$ is surjective and $h$ is nonzero. Moreover, $\rk(hp)=\rk(h) \leq \dim_K(B) < \dim_K(M)$. Thus, $hp$ is a nonzero radical endomorphism of $M$. The minimality of $\rk(f)=\dim_K(B)$ forces $\rk(h)=\dim_K(B)$. This proves injectivity of $h$.
\end{proof}

This allows us to prove the following:

\begin{proposition}
    $N$ is an indecomposable brick. Dually, $C$ is an indecomposable brick.
\end{proposition}

\begin{proof}
    Suppose that $N=\bigoplus_{j=1}^r N_j$, where $r\geq2$ and the $N_j$ are nonzero indecomposable modules. The sequence
    \begin{equation}\label{eq:original-extension}
     0\longrightarrow N\longrightarrow M\xrightarrow{p}B
     \longrightarrow0
    \end{equation}
    has a nonzero component in each $\Ext_A^1(B,N_j)$ by Lemma~\ref{lem:components}. Since $a(B)\subseteq N$, we can write $a$ as a map $B\to N$ followed by the inclusion into $M$.
    Since $a$ is nonzero at least one component $a_j:B\to N_j$ of this map is nonzero. Fix such a $j$. Its composition with $N_j\hookrightarrow M$ is injective by Lemma~\ref{eq:injective}, so $a_j$ is injective.
    
    Push out \eqref{eq:original-extension} along $N\to N_j$.
    This gives a nonsplit sequence 
    \begin{equation}\label{eq:pushout}
     0\longrightarrow N_j\xrightarrow{i}E\xrightarrow{v}B
     \longrightarrow0.
    \end{equation}
To see that this is nonsplit, let $\eta\in\Ext_A^1(B,N)$ be the class of
\eqref{eq:original-extension}, and let $\rho_j:N\to N_j$ be the
projection. The pushout represents
$\Ext_A^1(B,\rho_j)(\eta)=\eta_j$.
Since $M$ is indecomposable and $B,N_1,\ldots,N_r$ are nonzero,
Lemma~\ref{lem:components} gives $\eta_j\ne0$.

     Here $E=M/(\bigoplus_{h\ne j}N_h)$, with the summands
    viewed as submodules of $M$, by the construction of pushouts. In particular,
    \[
     \dim_K E=\dim_K N_j+\dim_K B<\dim_K M.
    \]
    Decompose $E=\bigoplus_{l=1}^s U_l$ into nonzero
    indecomposable summands. Every $U_l$ is a brick by
    minimality of $M$. Let $\epsilon_l:U_l\to E$ and
    $\pi_l:E\to U_l$ be the inclusions and projections, and set
    \[
     b_l=\pi_l i a_j:B\longrightarrow U_l,
     \qquad v_l=v\epsilon_l:U_l\longrightarrow B.
    \]
    
    Since $B$ is a brick, $v_l b_l$ is a scalar endomorphism.
    If $v_l b_l=\lambda\id_B$ with $\lambda\ne0$, then
    $\lambda^{-1}\epsilon_l b_l$ is a section of $v$, contrary
    to \eqref{eq:pushout} being nonsplit. Thus $v_l b_l=0$.
    It follows that $\epsilon_l b_l$ has image in
    $\ker (v)=i(N_j)$, so there is a unique map $c_l:B\to N_j$
    with
    \begin{equation}\label{eq:factor}
     i c_l=\epsilon_l b_l,
    \end{equation}
    by the universal property of the kernel.
  If $b_l\ne0$, then $c_l\ne0$. Composing $c_l$ with the
    original inclusion $N_j\hookrightarrow M$ and applying
    Lemma~\ref{eq:injective} shows that $c_l$ is injective.
    Equation~\eqref{eq:factor} then shows that $b_l$ is injective.
    Thus every $b_l$ is either zero or injective.
    
    On the other hand, $b_lv_l$ is an endomorphism of the brick
    $U_l$ satisfying
    \[
     (b_l v_l)^2=b_l(v_l b_l)v_l=0.
    \]
    Hence $b_l v_l=0$. If $b_l\ne0$, its injectivity implies
    $v_l=0$. Let $E_1$ be the sum of the $U_l$ with $b_l\ne0$,
    and let $E_2$ be the sum of the other summands. The map
    $ia_j$ is nonzero, so $E_1\ne0$. We have $v(E_1)=0$ because $b_l\ne0$ implies $v_l=0$. Therefore,
    \[
     \ker(v)=E_1\oplus\ker(v|_{E_2}).
    \]
    Since $\ker (v)\cong N_j$ is indecomposable, this forces
    $\ker(v|_{E_2})=0$. Since $v$ is surjective and vanishes
    on $E_1$, $E_2\ne0$ and $v|_{E_2}:E_2\to B$ is also surjective.
    It is therefore an isomorphism, whose inverse followed by
    $E_2\hookrightarrow E$ splits \eqref{eq:pushout}.
    This contradiction proves that $N$ is indecomposable.
    Since $0<\dim_K N<\dim_K M$, it is a brick.

    To prove that the cokernel $C$ is an indecomposable brick note that since $a$ is injective and $p$ is surjective, $\ker f=\ker p=N$ and $\operatorname{coker}f=C=M/a(B)$. Apply the kernel argument just proved over $A^{\mathrm{op}}$ to $D(M)$ and $D(f)$, using the duality. This implies the dual result. 
\end{proof}

The following information on homomorphism spaces will be useful later:

\begin{proposition}\label{prop hom spaces}
    $\Hom_A(B,M)=Ka$ and $\Hom_A(M,B)=Kp$.
\end{proposition}

\begin{proof}
    Let $q:M\to C$ be the quotient map. Since $pa=0$ as proven in Lemma~\ref{pa zero}, there is
    an epimorphism $\overline p:C\to B$ with
    $p=\overline p q$. For $h:B\to M$, the endomorphism
    $ph$ of $B$ is scalar. A nonzero scalar would make a
    scalar multiple of $h$ a section of $p$, giving
    $M\cong N\oplus B$. Since both summands are nonzero,
    this contradicts indecomposability of $M$. Thus $ph=0$.
    The endomorphism $(qh)\overline p$ of $C$ satisfies
    \[
     \big((qh)\overline p\big)^2
     =qh(\overline p q)h\overline p
     =qh(ph)\overline p=0.
    \]
    Since $C$ is a brick, $(qh)\overline p=0$.
    Surjectivity of $\overline p$ gives $qh=0$.
    Therefore $h$ factors through $a:B\to M$ and
    $\End_A(B)=K\id_B$ gives $h\in Ka$, by the universal property of the kernel.
    The reverse inclusion is immediate, so $\Hom_A(B,M)=Ka$.
    
    Now let $g:M\to B$. The scalar endomorphism $ga$ is zero,
    since a nonzero scalar would split the injection $a$ and
    give the nontrivial decomposition $M\cong B\oplus C$.
    Write $a=i_Na_N$, where $a_N:B\to N$ and $i_N:N\to M$
    are the inclusions using $a(B) \subseteq N$. The endomorphism $a_N g i_N$ of $N$
    satisfies
    \[
     (a_N g i_N)^2=a_N g(i_Na_N)g i_N
     =a_N(ga)g i_N=0.
    \]
    Since $N$ is a brick, this endomorphism is zero.
    Injectivity of $a_N$ gives $g i_N=0$. Hence $g$ factors
    through $M/N\cong B$ via $p$, and $\End_A(B)=K\id_B$
    gives $g\in Kp$, by the universal property of the cokernel. Thus $\Hom_A(M,B)=Kp$, proving the statement. 
\end{proof}

One can also describe the endomorphism of such a minimal nonbrick explicitly:

\begin{proposition}
    $\End_A(M)=K\id_M\oplus K(ap)$ and $(ap)^2=0$.
    In particular, $\End_A(M)\cong K[\varepsilon]/(\varepsilon^2)$.
\end{proposition}

\begin{proof}
   For every $u\in R$, Proposition~\ref{prop hom spaces} gives $pu\in Kp$. Consequently
    $u(N)\subseteq N$. If $u\in\rad R$, then $u$ is
    nilpotent, so its restriction to $N$ is a nilpotent scalar
    endomorphism of the brick $N$. Thus $u|_N=0$.
    It follows that $u=hp$ for a map $h:B\to M$.
    By  Proposition~\ref{prop hom spaces}, $h\in Ka$, so $u\in Kf$.
    Since $0\ne f\in\rad R$, we obtain $\rad R=Kf$.
    Together with $R/\rad R\cong K$, this gives
    $R=K\id_M\oplus Kf$. The sum is direct because
    $f\ne0$ is nilpotent and $\id_M$ is not.
    Finally $f^2=0$, so the map
    $K[\varepsilon]/(\varepsilon^2)\to R$ sending
    $\varepsilon$ to $f$ is an isomorphism.
\end{proof}

The following corollary summarizes all results proven in this subsection:

\begin{corollary}\label{lem:structure}
    Suppose that $A$ has a nonbrick, and choose a nonbrick $M$ with
    $\dim_K M$ minimal. Then there are a nonzero module $B$, an
    epimorphism $p:M\to B$, and a monomorphism $a:B\to M$ with
    $pa=0$ such that, putting
    \[
     N=\ker (p),\qquad C=M/a(B),
    \]
    the following hold:
    \begin{enumerate}[label=\textup{(\arabic*)},leftmargin=*]
    \item $B,N,C$ are indecomposable bricks of dimension strictly
    smaller than $\dim_K M$.
    \item $\Hom_A(B,M)=Ka$ and $\Hom_A(M,B)=Kp$.
    \item $\End_A(M)=K\id_M\oplus K(ap)$ and $(ap)^2=0$.
    In particular, $\End_A(M)\cong K[\varepsilon]/(\varepsilon^2)$.
    \end{enumerate}
\end{corollary}

\subsection{The Euler form}
We recall the definition of the Grothendieck group and the Euler form of a finite-dimensional algebra. For a finite-dimensional $A$-module $M$ denote the isomorphism class of $M$ by $[M]$. Recall the following definition:

\begin{definition}
    Let $F(A)$ be the free abelian group with generating set $\{[M] \mid M \in \mod A\}$. Let $U(A)$ be the subgroup of $F(A)$ which is generated by elements of the form
    \begin{equation*}
        [E]-[L]-[T]
    \end{equation*}
    for all short exact sequences $0\to L\to E\to T\to0$. Then 
    $$K_0(\mod A) \coloneq F(A)/U(A)$$
    denotes the \emph{Grothendieck group} of $A$.
\end{definition}

As a consequence of the Jordan--H\"older theorem one obtains that this group can be identified with the free abelian group generated by isomorphism classes of simple modules. In particular, under this identification $[M] \in K_0(\mod A)$ corresponds to 
$$\underline{\dim}(M) \coloneq ([M:S(1)], \dots, [M:S(n)]),$$
where $[M:S(i)]$ denotes the Jordan-H\"older multiplicity of $S(i)$ in $M$. Note that this does not fully determine the isomorphism class of $M$. Let us recall the definition of the Euler form. From now on for the remainder of this subsection, assume $d=\gldim A<\infty$.

\begin{definition}
    Let $A$ be a finite-dimensional $K$-algebra with $d=\gldim A<\infty$. The formula
    \[
     \langle[X],[Y]\rangle_A
     =\sum_{i=0}^{d}(-1)^i\dim_K\Ext_A^i(X,Y)
    \]
    defines an integer-valued bilinear form on $K_0(\mod A)$,
    where $\Ext_A^0(X,Y)=\Hom_A(X,Y)$. We also obtain a quadratic form
    \begin{equation*}
        q_A(x)=\langle x,x\rangle_A,
    \end{equation*}
    which is called the \emph{Euler form} of $A$.
\end{definition}
 
Indeed, let $0\to L\to E\to T\to0$ be short exact. Then one obtains a  long exact sequence by applying $\Hom_A(-,Y)$, which terminates after degree $d$ by the assumption $d=\gldim A<\infty$.
The alternating sum of the dimensions in a finite exact sequence of
vector spaces is zero, and therefore
\[
 \chi_A(E,Y)=\chi_A(L,Y)+\chi_A(T,Y).
\]
Applying $\Hom_A(X,-)$ similarly gives
$\chi_A(X,E)=\chi_A(X,L)+\chi_A(X,T)$.
Hence $\chi_A$ respects the relations defining $K_0(\mod A)$ in
both variables and induces a unique integer-valued bilinear pairing
\[
 \langle-,-\rangle_A:K_0(\mod A)\times K_0(\mod A)\longrightarrow\mathbb Z,
 \qquad \langle[X],[Y]\rangle_A=\chi_A(X,Y).
\]
The following observations are useful:

\begin{lemma}\label{lem:euler}
\begin{itemize}
    \item[(i)] If $X$ is selforthogonal, then
    $q_A([X])=\dim_K\End_A(X)$.
    \item[(ii)] For all $m,b\in K_0(\mod A)$,
        \begin{equation}\label{eq:quadratic}
         q_A(m-2b)=2q_A(m-b)+2q_A(b)-q_A(m).
        \end{equation}
\end{itemize}
\end{lemma}

\begin{proof}
Part (i) follows because all positive-degree terms vanish by selforthogonality.

For (ii), set $s=\langle m,b\rangle_A+\langle b,m\rangle_A$.
Bilinearity gives
\begin{align*}
     q_A(m-b)&=q_A(m)-s+q_A(b) \\
 q_A(m-2b)&=q_A(m)-2s+4q_A(b). 
\end{align*}
Therefore, we can calculate
\begin{align*}
    q_A(m-2b)&=q_A(m)-2s+4q_A(b)   \\
    &=q_A(m)-2q_A(m)-2q_A(b)+2q_A(m-b)+4q_A(b) \\
    &=2q_A(m-b)+2q_A(b)-q_A(m).
\end{align*}
\end{proof}

\subsection{The proof of the main theorem}
For readability let us restate the main theorem:

\begin{theorem}\label{thm:main}
Let $A$ be a selforthogonal finite-dimensional algebra over
an algebraically closed field $K$. Then every indecomposable
module in $\mod A$ is a brick.
\end{theorem}

\begin{proof}
Theorem~\ref{maintheorem1} gives $\gldim A<\infty$. Suppose, for a contradiction, that
$A$ has a nonbrick. Choose one, denoted by $M$, with
$\dim_K M$ minimal, and use the notation of
Corollary~\ref{lem:structure}. In particular, $B,N,C$ are
nonzero indecomposable bricks, $\dim_K\End_A(M)=2$,
and $a(B)\subseteq N$. Put
\[
 H=N/a(B).
\]
We have short exact sequences
\begin{align}
 &0\longrightarrow N\xrightarrow{i_N}M\xrightarrow{p}B
   \longrightarrow0,\label{eq:main1}\\
 &0\longrightarrow B\xrightarrow{a_N}N\longrightarrow H
   \longrightarrow0,\label{eq:main2}\\
 &0\longrightarrow H\longrightarrow C\xrightarrow{\overline p}B
   \longrightarrow0.\label{eq:main3}
\end{align}
Here $a=i_Na_N$, and \eqref{eq:main3} is obtained from
\eqref{eq:main1} by quotienting by $a(B)$: the map $p$
induces $\overline p:M/a(B)\to B$ with kernel $N/a(B)$.

We first compute $\Ext_A^1(B,N)$. Applying $\Hom_A(M,-)$
to \eqref{eq:main1} gives the exact segment
\[
 \End_A(M)\xrightarrow{u\mapsto pu}\Hom_A(M,B)
 \longrightarrow\Ext_A^1(M,N)
 \longrightarrow\Ext_A^1(M,M).
\]
The first map is surjective because $\Hom_A(M,B)=Kp$
and $\id_M$ maps to $p$. The last term is zero because
$M$ is indecomposable and $A$ is selforthogonal.
Exactness thus gives $\Ext_A^1(M,N)=0$.
Applying $\Hom_A(-,N)$ to \eqref{eq:main1} gives
\[
 \Hom_A(M,N)\longrightarrow\End_A(N)
 \xrightarrow{\delta}\Ext_A^1(B,N)
 \longrightarrow\Ext_A^1(M,N)=0.
\]
The connecting map $\delta$ is surjective. By the pushout description of the connecting map, $\delta(u)$ is the class of the
pushout of \eqref{eq:main1} along $u:N\to N$. In particular,
$\delta(\id_N)$ is the class of \eqref{eq:main1}. This class is nonzero:
otherwise $M\cong N\oplus B$, contradicting its
indecomposability. Since $\End_A(N)=K\id_N$, we conclude
\begin{equation}\label{eq:extBN}
 \dim_K\Ext_A^1(B,N)=1.
\end{equation}

Next apply $\Hom_A(B,-)$ to \eqref{eq:main2}. The last and the first term of the exact sequence
\[
 \Ext_A^1(B,B)\longrightarrow\Ext_A^1(B,N)
 \longrightarrow\Ext_A^1(B,H)
 \longrightarrow\Ext_A^2(B,B)
\]
are zero since $B$ is indecomposable and
selforthogonal. It follows from \eqref{eq:extBN} that
\begin{equation}\label{eq:extBH}
 \Ext_A^1(B,H)\cong\Ext_A^1(B,N),\qquad
 \dim_K\Ext_A^1(B,H)=1.
\end{equation}
In particular $H\ne0$.

Write $H=\bigoplus_{j=1}^r H_j$ with $r\geq1$ and all
$H_j$ nonzero and indecomposable. Since $C$ is
indecomposable, Lemma~\ref{lem:components} applied to
\eqref{eq:main3} implies that its class has a nonzero
component in each $\Ext_A^1(B,H_j)$. Hence
\[
 1=\dim_K\Ext_A^1(B,H)
  =\sum_{j=1}^r\dim_K\Ext_A^1(B,H_j)\geq r.
\]
Thus $r=1$, so $H$ is indecomposable. Moreover,
\[
 \dim_K H=\dim_K(N)-\dim_K(B)=\dim_K M-2\dim_K B<\dim_K M.
\]
The minimality of $M$ now gives $\End_A(H)=K\id_H$.

All four modules $M,B,N,H$ are indecomposable, hence
selforthogonal by hypothesis. Lemma~\ref{lem:euler}(i)
and Corollary~\ref{lem:structure} give
\[
 q_A([M])=2,\qquad q_A([B])=q_A([N])=q_A([H])=1.
\]
On the other hand, \eqref{eq:main1} and \eqref{eq:main2}
give $[N]=[M]-[B]$ and $[H]=[M]-2[B]$ in $K_0(\mod A)$.
Using \eqref{eq:quadratic} with $m=[M]$ and $b=[B]$, we get
\[
 q_A([H])=2q_A([N])+2q_A([B])-q_A([M])
 =2\cdot1+2\cdot1-2=2.
\]
This contradicts $q_A([H])=1$ in $\mathbb Z$. In particular,
the contradiction remains in characteristic two: the numbers in the Euler form are integer dimensions, not elements of $K$.
Therefore no nonbrick exists.
\end{proof}

\begin{corollary}
Let $A$ be a self-orthogonal finite-dimensional algebra. Every indecomposable
module $X$ satisfies $q_A([X])=1$.
\end{corollary}

\begin{proof}
Selforthogonality and Lemma~\ref{lem:euler}(i) give
$q_A([X])=\dim_K\End_A(X)$, and Theorem~\ref{thm:main}
identifies the latter dimension with one.
\end{proof}

We saw that we have the strict inclusions of algebras:
$$\{\text{representation-directed algebras}\} \subset \{\text{selforthogonal algebras}\} \subset \{\text{locally representation-directed algebras}\}.$$
They are strict as the following examples show:

\begin{example}
    \begin{itemize}
        \item[(i)] The cyclic Nakayama algebra with Kupisch series [2,3,2,3] is selforthogonal as discussed in Example \ref{example:2,3,2,3}, but not representation-directed, since it is not acyclic.
        \item[(ii)] The cyclic Nakayama algebra with Kupisch series [2,2] is locally representation-directed as discussed in Example \ref{example:loc:rep:dir} but not selforthogonal. Indeed, in terms of quivers and relations this algebra is given by  $A=KQ/I$ where $Q$ is given by 
        \[\begin{tikzcd}
        	1 & 2
        	\arrow["a", shift left, from=1-1, to=1-2]
        	\arrow["b", shift left, from=1-2, to=1-1]
        \end{tikzcd}\]
        and $I=\langle ab,ba \rangle$. The simple module $S(1)$ has a periodic projective resolution
        \begin{equation*}
            \cdots \rightarrow P(1) \rightarrow P(2) \rightarrow P(1) \rightarrow S(1) \rightarrow 0.
        \end{equation*}
        In particular, $\pdim S(1) = \infty $ showing that $A$ has infinite global dimension, so it cannot be selforthogonal by Theorem \ref{maintheorem1}. More explicitly,
        \begin{equation*}
            \Ext_A^{2}(S(1),S(1))\cong\Ext_A^1(\Omega^1(S(1)),S(1))\cong K.
        \end{equation*}
    \end{itemize}
\end{example}

\subsection{Schurian property}
Recall that a basic algebra $A$ is called \emph{Schurian} if
$\dim_K e_iAe_j\leq1$ for all primitive idempotents $e_i,e_j$
in a complete set of pairwise orthogonal primitive idempotents. Note that $[P(i):S(j)]=\dim_Ke_iAe_j$ counts how often each simple module occurs in the composition series of each projective module, so for Schurian algebras each simple module occurs in the composition series of each projective module at most once. In particular, the Cartan matrix only has entries $0$ and $1$.

\begin{proposition}\label{prop:schurian}
Let $A$ be a selforthogonal finite-dimensional algebra over an
algebraically closed field $K$. Then
$\dim_K\Hom_A(P,Q)\leq1$ for all indecomposable projective
modules $P,Q$. In particular, if $A$ is basic, then $A$ is Schurian.
\end{proposition}

\begin{remark}
    Note that for a basic algebra $A$ we have $\Hom_A(P(i),P(j))=\Hom_A(e_iA,e_jA) \cong e_jAe_i$ which explains why this implies that $A$ is Schurian.
\end{remark}

\begin{proof}

Since over an algebraically closed field, every finite-dimensional algebra is Morita equivalent to a quiver algebra and being Schurian is invariant under Morita equivalence, we can assume that $A=KQ/I$ is given by a quiver $Q$ with admissible relations $I$.

Choose a complete set $e_1,\ldots,e_n$ of pairwise orthogonal
primitive idempotents of $A$. For each $h$, the module $e_hA$ is
indecomposable, so Theorem \ref{thm:main} gives
\[
 e_hAe_h\cong\End_A(e_hA) \cong K\id_{e_hA},
\]

Fix $i\ne j$, put $e=e_i+e_j$, and write $C=eAe$.
The functor $F=-\otimes_C eA:\operatorname{mod}C\to\mod A$
is left adjoint to $(-)e$, and its unit is an isomorphism:
\[
 (FX)e=(X\otimes_C eA)e
 \cong X\otimes_C eAe=X\otimes_C C\cong X.
\]
Consequently, naturally in $X,Y\in\operatorname{mod}C$,
\[
 \Hom_A(FX,FY)\cong\Hom_C(X,(FY)e)\cong\Hom_C(X,Y).
\]
Thus $F$ is fully faithful and therefore
it induces an algebra isomorphism $\End_C(X)\cong\End_A(FX)$
and preserves indecomposability
\cite[Chapter~I, Theorem~6.8(a)--(c)]{ASS}.
It also reflects isomorphisms: if $FX\cong FY$, applying
$(-)e$ gives $X\cong Y$. Consequently, if $A$ is representation-finite,
then so is $C$. 
Since $A$ is selforthogonal, every indecomposable $A$-module is a brick by Theorem~\ref{thm:main} and thus also $C$ has the property that every indecomposable
module is a brick.

Setting $J=e(\rad A)e$, we have
$J=\rad C$, by
\cite[Section~21, Theorem~21.10]{Lam}.
For $h=i,j$, the space $e_h(\rad A)e_h$ is
zero since it consists of nilpotent elements of $e_hAe_h \cong \End_A(e_hA) \cong K$.
We thus have
\[
 \rad C=e_iAe_j\oplus e_jAe_i \ \text{and} \ (\rad C)^2=0.
\]
Suppose that $\dim_K e_iAe_j\geq2$. Choose a subspace
$U\subseteq e_iAe_j$ of codimension two. Since $(\rad C)^2=0$
and $e_hAe_h \cong K$ for $h=i,j$, the subspace
\[
 I=U\oplus e_jAe_i
\]
is a two-sided ideal of $C$.
Indeed, multiplication on either side by $J$ annihilates
$I$, while multiplication by $e_i$ or $e_j$ on either side preserves
both $U$ and $e_jAe_i$. 
We can identify
$C/I$ with the
path algebra of the Kronecker quiver. 
To see this explicitly, choose $x,y\in e_iAe_j$ whose
classes form a basis of $e_iAe_j/U$, and use bars to denote classes
modulo $I$. Then
\[
 C/I=K\bar e_i\oplus K\bar e_j\oplus K\bar x\oplus K\bar y,
 \qquad
 \bar e_i\bar x=\bar x=\bar x\bar e_j,
 \quad
 \bar e_i\bar y=\bar y=\bar y\bar e_j.
\]
All products of two elements of $K\bar x\oplus K\bar y$ vanish.
Let $\Gamma$ have vertices $i,j$ and two arrows $\alpha,\beta:i\to j$.
There are no paths of length two in $\Gamma$. Sending the stationary
paths to $\bar e_i,\bar e_j$ and the arrows to $\bar x,\bar y$ is
therefore a surjective algebra homomorphism $K\Gamma\to C/I$.
Both algebras are 4-dimensional, so the map is an
isomorphism and $C/I$ is isomorphic to the path algebra $KQ$ with $Q$ the Kronecker quiver, which is representation-infinite.
Thus with $C/I$ also $C$ is representation-infinite, a contradiction to the fact from earlier that $C$ is representation-finite.
This contradiction shows that we must have $\dim e_i A e_j \leq 1$ for all $i,j$ and thus $A$ is Schurian.
\end{proof}

\subsection*{Statement on AI usage}
We want to promote a transparent use of AI and therefore explicitly state what AI was used for when writing this paper and what it was not used for. The proof of Theorem 1.1 is entirely human written. The proof of Theorem 1.2 was found by AI; the proof technique is heavily based on \cite{HU}. The version written in this paper was checked by humans and brought into a more cohesive form. The same holds for Proposition \ref{prop:schurian}. The proof of Theorem 1.3 was built on a seminar talk by Finn Bauwens and Sven Schmitz given in 2024, which was entirely prepared without AI. In this talk also theorem \ref{maintheorem1} was presented. We used AI to polish this proof and wrote the proof of Theorem 4.9 with the help of AI. Moreover, the entire paper was proofread by AI and we used AI for literature search and to prepare the references. For all of this we used the AI model ChatGPT Pro. The authors have typed and checked everything carefully themselves and take full responsibility for the correctness of the results presented in this paper.

%%%%%%%%%%%%%%%%%%%%%%%%%%%%%%
\subsection*{Acknowledgements}
%%%%%%%%%%%%%%%%%%%%%%%%%%%%%%
We thank Jeremy Rickard for useful discussion that lead to a simpler proof of theorem \ref{maintheorem1}.
This research started at the Junior Research Retreat in Burbach 2026 which was supported by the
Hausdorff School for Mathematics (HSM) and funded by the Deutsche Forschungsgemeinschaft (DFG,
German Research Foundation) under Germany's Excellence Strategy - EXC-2047/2 - 390685813.
Carolin Hartung is supported by the Deutsche Forschungsgemeinschaft (DFG, German Research Foundation) under
Germany's Excellence Strategy - GZ 2047/1, Projekt-ID 390685813.

\end{document}